\documentclass[10pt,a4paper]{article}
\usepackage[T1]{fontenc}
\usepackage[utf8]{inputenc}
\usepackage[margin=1in]{geometry}
\usepackage{amsmath,amssymb,amsthm}
\usepackage[hidelinks]{hyperref}

\newtheorem{theorem}{Theorem}[section]
\newtheorem{lemma}[theorem]{Lemma}
\newtheorem{proposition}[theorem]{Proposition}
\newtheorem{fact}[theorem]{Fact}
\newcommand{\E}{\mathbb E}
\newcommand{\Prob}{\mathbb P}
\newcommand{\R}{\mathbb R}
\newcommand{\op}{\mathrm{op}}
\newcommand{\ind}{\mathbf 1}
\newcommand{\kless}{\overset{\kappa}{\lesssim}}
\newcommand{\kapprox}{\overset{\kappa}{\approx}}
\DeclareMathOperator{\Log}{Log}
\DeclareMathOperator{\tr}{tr}
\newcommand{\norm}[1]{\left\lVert#1\right\rVert}
\newcommand{\bignorm}[1]{\Big\lVert#1\Big\rVert}

\title{Two-sided estimates for the spectral norm of matrices
with independent entries}
\author{Rafał Meller\\
Institute of Mathematics\\
University of Warsaw\\
Banacha 2, 02-097 Warszawa, Poland\\
\href{mailto:r.meller@mimuw.edu.pl}{r.meller@mimuw.edu.pl}}
\date{}

\begin{document}
\maketitle

\begin{abstract}
We estimate the expectation of the operator norm of the random matrix
$(a_{ij}X_{ij})_{i,j\le n}$, where $(a_{ij})_{i,j\le n}$ is an arbitrary
real matrix and $X_{ij}$ are independent, centered random variables
satisfying $\|X_{ij}\|_{2p}\le\kappa\|X_{ij}\|_p$ for every $p\ge1$.
We prove the upper bound conjectured by Latała and Świątkowski, with
a constant depending only on $\kappa$. This removes the power of the
iterated logarithm in the estimate for symmetric random variables.
The proof extends Fang's argument for Rademacher variables. Its main
ingredient is a comparison of moments of polynomials after a bounded
random perturbation of the entries. We also show that the factor
$\sqrt{\log p}$ in the estimate of weak $p$-th moments by means of
restrictions to $p$ entries is necessary.

\end{abstract}

\section{Introduction}

Let $A=(a_{ij})_{i,j\le n}$ be a deterministic matrix and let
$(X_{ij})_{i,j\le n}$ be independent, centered random variables.
We are interested in two-sided estimates of
\[
 \E\|(a_{ij}X_{ij})_{i,j\le n}\|_{\op}
 =\E\sup_{v,w\in B_2}\sum_{i,j\le n}a_{ij}X_{ij}v_iw_j.
\]
Here and subsequently $\|\cdot\|_{\op}$ denotes the operator norm
between Euclidean spaces and $B_2$ stands for the Euclidean unit ball
in the appropriate dimension. We write $[n]:=\{1,\ldots,n\}$,
$\Log x:=\log(x\vee e)$ for $x>0$ and $\|X\|_p:=(\E|X|^p)^{1/p}$.
For two nonnegative functions $f,g$ we write $f\lesssim g$ if
$f\le Cg$ for a numerical constant $C$, and $f\approx g$ if
$f\lesssim g$ and $g\lesssim f$. The notation $f\kless g$ and
$f\kapprox g$ allows the constants to depend on $\kappa$ only.
The constants may differ at each occurrence.

The operator norm of a matrix is at least the Euclidean length of
each of its rows and columns. In the Gaussian case these quantities
suffice to estimate the expectation of the norm. Indeed, if
$(g_{ij})_{i,j\le n}$ are independent standard Gaussian random variables,
then
\[
 \E\|(a_{ij}g_{ij})_{i,j\le n}\|_{\op}
 \approx \E\max_i\|(a_{ij}g_{ij})_j\|_2
       + \E\max_j\|(a_{ij}g_{ij})_i\|_2 .
\]
This follows by integrating the estimate of Latała, van Handel and
Youssef \cite[Corollary 4.1]{LvHY} for $p=\infty$ and coefficients
$|a_{ij}|$.

Let $(\varepsilon_{ij})_{i,j\le n}$ be independent Rademacher random
variables, i.e., $\Prob(\varepsilon_{ij}=1)=\Prob(\varepsilon_{ij}=-1)=1/2$.
In this case the sum of the two maxima is deterministic and equals
\[
 M(A):=\max_i\|(a_{ij})_j\|_2+\max_j\|(a_{ij})_i\|_2 .
\]
To see why an additional term is needed, consider a block diagonal
matrix consisting of $2^{d^2}$ copies of the $d\times d$ matrix of
ones, cf.\ \cite[Section 1]{F}. Then $M(A)=2\sqrt d$, whereas
\[
 \Prob\{\|(a_{ij}\varepsilon_{ij})_{i,j\le n}\|_{\op}=d\}
 \ge 1-(1-2^{-d^2})^{2^{d^2}}\ge 1-e^{-1}.
\]
Indeed, it suffices that all the signs in one of the blocks be positive,
and the Frobenius norm of every block is $d$.

For $p\ge1$ we define, as in \cite{M},
\begin{equation}\label{eq:weak}
 R_X(A,p):=\sup_{v,w\in B_2}
 \norm{\sum_{i,j\le n}a_{ij}X_{ij}v_iw_j}_p .
\end{equation}
We put $R_X(A):=R_X(A,\Log n)$. The order of the moment in this
definition is suggested by the preceding example. Taking $v=w$ equal
to $1/\sqrt d$ on a fixed block and zero elsewhere, we get
$R_\varepsilon(A,p)\ge d\,2^{-d^2/p}$. Thus $R_\varepsilon(A)$
is of order $d$. However, the same estimate holds if we keep only
one of the blocks and put zeros elsewhere. In the latter case the
norm is just that of a $d\times d$ Rademacher matrix and its expectation
is of order $\sqrt d$, cf.\ \cite[Example 2.7]{L}.

This example motivates the quantity introduced by Latała and
Świątkowski \cite{LS}. We use the convention of \cite{M} for the order
of the moment and put
\begin{equation}\label{eq:deletion}
 D(A,X):=\max_{1\le k\le n}\ \min_{\substack{I\subseteq[n]\\ |I|\le k}}
 \ \sup_{v,w\in B_2}
 \norm{\sum_{i,j\notin I}a_{ij}X_{ij}v_iw_j}_{\Log k}.
\end{equation}
The sum is over $i,j\in[n]\setminus I$. The same set $I$ is used
for the rows and columns. It may depend on $k$.
In the first example, for $k=2^{d^2-1}$, every admissible $I$ leaves
at least one block intact. In the second example the only nonzero block
can be removed as soon as $k\ge d$.

We assume that for some $\kappa\ge1$,
\begin{equation}\label{eq:regular}
 \|X_{ij}\|_{2p}\le\kappa\|X_{ij}\|_p
 \qquad\text{for all }p\ge1\text{ and }i,j\le n .
\end{equation}
Under the normalization $\E|X_{ij}|=1$, Latała and Świątkowski
\cite[Theorem 4.1]{LS} showed that
\begin{equation}\label{eq:lower}
 M(A)+D(A,X)\kless \E\|(a_{ij}X_{ij})_{i,j\le n}\|_{\op}.
\end{equation}
They conjectured that the reverse inequality holds as well
\cite[Conjecture 4.3]{LS}.

For Rademacher random variables Latała \cite[Theorems 1.1 and 1.9]{L}
proved the conjecture when $a_{ij}\in\{0,1\}$ and obtained the upper
bound with an additional factor $\Log\Log\Log n$ for arbitrary
coefficients. For independent symmetric random variables satisfying
\eqref{eq:regular} and $\E|X_{ij}|=1$, the estimate obtained in
\cite[Theorem 1.1]{M} reads
\[
 \E\|(a_{ij}X_{ij})_{i,j\le n}\|_{\op}
 \kless (\Log\Log n)^{C(\kappa)}\big(M(A)+D(A,X)\big).
\]
In the proofs of \cite[Theorems 1.8 and 1.9]{L} the triple logarithm
arises when the estimates for different ranges of $|a_{ij}|$ are
added. A different approach, suggested in \cite[Remark 1.4]{L} and
carried out for Rademacher variables by Fang
\cite[Theorems 1.1 and 1.3]{F}, consists in estimating the expected
trace of an even power of a symmetric matrix. This allows one to treat
all the coefficients simultaneously. We show that this approach also
works for random variables satisfying \eqref{eq:regular}.

\begin{theorem}\label{thm:main}
Let $(X_{ij})_{i,j\le n}$ be independent, centered random variables such
that $\E|X_{ij}|=1$ and $\|X_{ij}\|_{2p}\le\kappa\|X_{ij}\|_p$ for every
$p\ge1$. Then for any real matrix $A=(a_{ij})_{i,j\le n}$,
\begin{equation}\label{eq:upper}
 \E\|(a_{ij}X_{ij})_{i,j\le n}\|_{\op}
 \le C\kappa^2\big(M(A)+D(A,X)\big),
\end{equation}
where $C$ is an absolute constant. In particular,
\begin{equation}\label{eq:main}
 \E\|(a_{ij}X_{ij})_{i,j\le n}\|_{\op}\kapprox M(A)+D(A,X).
\end{equation}
\end{theorem}

Since $D(A,X)\le R_X(A)$, we also obtain
\begin{equation}\label{eq:untrimmed}
 \E\|(a_{ij}X_{ij})_{i,j\le n}\|_{\op}
 \lesssim \kappa^2\big(M(A)+R_X(A)\big).
\end{equation}
Thus the factors depending on the dimension in (5) and (6) of
\cite{M} can be omitted. For symmetric $A$, $M(A)=2\max_i\|(a_{ij})_j\|_2$,
so \eqref{eq:untrimmed} also removes the dependence on the maximal
degree of the graph associated with $A$ in \cite[Theorem 1.5]{M}.

It is natural to ask how to estimate the quantity $R_X(A,p)$.
For Rademacher random variables and $a_{ij}\in\{0,1\}$,
Latała and Świątkowski \cite[Proposition 1.4]{LS} showed that it
suffices to consider the operator norms of matrices obtained by
retaining at most $p$ entries of $A$. For arbitrary coefficients put
\[
 S_p(A):=\max_{\substack{I\subseteq[n]\times[n]\\ |I|\le p}}
 \bignorm{(|a_{ij}|\ind_{\{(i,j)\in I\}})_{i,j\le n}}_{\op}.
\]
By \cite[Proposition 1.5]{LS},
\begin{equation}\label{eq:sparse-upper}
 \tfrac12 S_p(A)\le R_\varepsilon(A,p)
         \lesssim\sqrt{\Log p}\,S_p(A).
\end{equation}
The authors asked whether the logarithmic factor in this estimate is
necessary. The following theorem answers their question.

\begin{theorem}\label{thm:sparse}
For every $p\ge1$,
\begin{equation}\label{eq:sharp-p}
 \sup_{n\ge1}\ \sup_{0\ne A\in\R^{n\times n}}
 \frac{R_\varepsilon(A,p)}{M(A)+S_p(A)}
 \approx \sqrt{\Log p}.
\end{equation}
Moreover, for every $n\ge1$,
\begin{equation}\label{eq:sharp-n}
 \sup_{0\ne A\in\R^{n\times n}}
 \frac{\E\|(a_{ij}\varepsilon_{ij})_{i,j\le n}\|_{\op}}
      {M(A)+S_{\Log n}(A)}
 \approx \sqrt{\Log\Log n}.
\end{equation}
\end{theorem}

Thus the loss in \eqref{eq:sparse-upper} persists even if we add
$M(A)$ to the denominator. Theorem~\ref{thm:sparse} also gives the
optimal order of the factor in \cite[Theorem 1.2]{M}. We explain the
change of normalization in Section~\ref{sec:sparse}.

Theorem~\ref{thm:main} yields the following estimate of moments of
the operator norm.

\begin{theorem}\label{thm:moments}
Let $X_{ij}$ be independent, centered random variables such that
$\E|X_{ij}|=1$ and $\|X_{ij}\|_{2q}\le\kappa\|X_{ij}\|_q$ for all $q\ge1$.
Then for any real $n\times n$ matrix $A$ and $p\ge1$,
\begin{equation}\label{eq:moments}
 \left(\E\|(a_{ij}X_{ij})_{i,j\le n}\|_{\op}^p\right)^{1/p}
 \kapprox M(A)+D(A,X)+R_X(A,p).
\end{equation}
\end{theorem}

\begin{proof}
Apply the comparison of weak and strong moments of Latała and
Strzelecka \cite[Theorem 1.1]{LSt} to the independent coordinates
$X_{ij}$ and the set
$T:=\{(a_{ij}v_iw_j)_{i,j\le n}:v,w\in B_2\}$. By \eqref{eq:regular},
\[
 \left(\E\|(a_{ij}X_{ij})_{i,j\le n}\|_{\op}^p\right)^{1/p}
 \kless \E\|(a_{ij}X_{ij})_{i,j\le n}\|_{\op}+R_X(A,p).
\]
The left hand side dominates each term on the right hand side.
The assertion follows from \eqref{eq:main}.
\end{proof}

Since $D(A,X)\le R_X(A,\Log n)$, the right hand side of
\eqref{eq:moments} is bounded by $M(A)+2R_X(A,p\vee\Log n)$.
This gives the estimate in \cite[Theorem 1.4]{M} without the power
of $\Log\Log n$.

The main step in the proof of Theorem~\ref{thm:main} is an estimate
for even moments. For an $r\times s$ matrix $B=(b_{ij})$ put
\[
 Z_X(B):=(b_{ij}X_{ij})_{i\le r,j\le s},\qquad
 H_X(B):=\begin{pmatrix}0&Z_X(B)\\ Z_X(B)^{\mathsf T}&0\end{pmatrix}.
\]
For rectangular matrices the definitions of $M(B)$ and $R_X(B,p)$
are the same as above, with $v\in B_2^r$ and $w\in B_2^s$ in
\eqref{eq:weak}. We write $A_{I,J}:=(a_{ij})_{i\in I,j\in J}$ for a
submatrix of $A$ and restrict $(X_{ij})$ to the same rows and columns.

\begin{proposition}\label{prop:trace}
Let $B$ be a real $r\times s$ matrix and let $(X_{ij})_{i\le r,j\le s}$
be independent, centered random variables such that $\E|X_{ij}|=1$
and $\|X_{ij}\|_{2p}\le\kappa\|X_{ij}\|_p$ for all $p\ge1$.
Then for every positive integer $m$,
\begin{equation}\label{eq:trace}
 \left(\frac{\E\tr H_X(B)^{2m}}{r+s}\right)^{1/(2m)}
 \lesssim \kappa M(B)+\kappa^2 R_X(B,2m).
\end{equation}
\end{proposition}

\noindent\textbf{Organization of the paper.}
In Section~\ref{sec:tools} we collect the estimates needed in the
proofs. In Section~\ref{sec:main} we deduce Theorem~\ref{thm:main}
from Proposition~\ref{prop:trace}. The main point is to choose the
submatrices so that the order of the moment needed in \eqref{eq:trace}
does not exceed the order available in \eqref{eq:deletion}.
Section~\ref{sec:trace} is devoted to the proof of
Proposition~\ref{prop:trace}. We explain there why the argument for
Rademacher variables requires a modification even for bounded symmetric
random variables. In Section~\ref{sec:sparse} we prove
Theorem~\ref{thm:sparse} by constructing a matrix with entries of
several different orders of magnitude.

\section{Tools}\label{sec:tools}

We start with a fact which will be used twice, in estimating the
moments of the operator norm of a submatrix and in the proof of
Theorem~\ref{thm:sparse}.

\begin{fact}\label{fact:net}
For every $d\ge1$ there is a subset $\mathcal N_d$ of the Euclidean
unit sphere in $\R^d$ of cardinality at most $9^d$ such that for any
$d\times d$ matrix $B$,
\[
 \|B\|_{\op}\le 2\max_{v,w\in\mathcal N_d}|v^{\mathsf T}Bw|.
\]
If $B$ is symmetric, then
$\|B\|_{\op}\le 2\max_{v\in\mathcal N_d}|v^{\mathsf T}Bv|$.
\end{fact}

\begin{proof}
We use the same net as in \cite[Section 2.3]{F}. Let $\mathcal N_d$
be a maximal $1/4$-separated subset of the sphere. The balls of radius
$1/8$ centered at its points have disjoint interiors and are contained
in the ball of radius $9/8$ centered at zero. Thus $|\mathcal N_d|\le9^d$.
Given unit vectors $v,w$, choose $v',w'\in\mathcal N_d$ within $1/4$
of $v,w$, respectively. Then
\[
 |v^{\mathsf T}Bw-(v')^{\mathsf T}Bw'|
 \le |(v-v')^{\mathsf T}Bw|+|(v')^{\mathsf T}B(w-w')|
 \le \tfrac12\|B\|_{\op}.
\]
For symmetric $B$ take $v=w$ to be a unit eigenvector corresponding
to an eigenvalue of maximal modulus and choose $v'=w'$.
\end{proof}

The next lemma will allow us to estimate the part of the matrix
consisting of small coefficients. Only the fourth moments will be
needed here. We denote the Frobenius norm by $\|\cdot\|_{\mathrm F}$.

\begin{lemma}\label{lem:small}
Let $(X_{ij})_{i,j\le n}$ be independent, centered random variables
such that $\max_{i,j}\|X_{ij}\|_4\le L$. Assume that a real matrix
$B=(b_{ij})_{i,j\le n}$ satisfies
\[
 \max_i\Big(\sum_j b_{ij}^2\Big)^{1/2}\le a,\qquad
 \max_j |b_{ij}|\le b\,i^{-3/2}\quad(i\le n).
\]
Then
\[
 \E\|(b_{ij}X_{ij})_{i,j\le n}\|_{\op}^2\lesssim L^2(a^2+ab).
\]
\end{lemma}

\begin{proof}
Put $W:=Z_X(B)$ and $G:=WW^{\mathsf T}$. Since $\E G$ is diagonal,
\[
 \E\|W\|_{\op}^2=\E\|G\|_{\op}
 \le L^2a^2+\big(\E\|G-\E G\|_{\mathrm F}^2\big)^{1/2}.
\]
To estimate the last term, let $i\ge k$. By independence across
columns and the Cauchy--Schwarz inequality,
\begin{align*}
 \E|G_{ik}-\E G_{ik}|^2
 &=\sum_j b_{ij}^2 b_{kj}^2\operatorname{Var}(X_{ij}X_{kj})\\
 &\le L^4\max_j b_{ij}^2\sum_j b_{kj}^2
 \le L^4a^2b^2 i^{-3}.
\end{align*}
This also holds for $i=k$, since $\operatorname{Var}(X_{ij}^2)\le L^4$.
Consequently,
\[
 \E\|G-\E G\|_{\mathrm F}^2
 \le 2L^4a^2b^2\sum_{i=1}^n\sum_{k=1}^i i^{-3}
 \lesssim L^4a^2b^2,
\]
which finishes the proof.
\end{proof}

\section{Proof of Theorem~\ref{thm:main}}\label{sec:main}

We will deduce the main result from Proposition~\ref{prop:trace},
which we prove in the next section. Since
$\|Z_X(B)\|_{\op}^{2m}=\|H_X(B)\|_{\op}^{2m}\le\tr H_X(B)^{2m}$,
for any $r\times s$ submatrix $B$ of $A$ we have
\begin{equation}\label{eq:block}
 \bignorm{\|Z_X(B)\|_{\op}}_{2m}
 \lesssim (r+s)^{1/(2m)}\big(\kappa M(B)+\kappa^2 R_X(B,2m)\big).
\end{equation}
For instance, taking $B=A$ and $m=\lfloor(\log n)/2\rfloor$ for $n\ge8$
gives \eqref{eq:untrimmed}, since $\tfrac12\log n\le2m\le\log n$.
To obtain the smaller quantity $D(A,X)$ we use the permutation
argument of \cite[Remark 4.5]{LS}, cf.\ also \cite[Section 3]{F}.

\begin{proof}[Proof of Theorem~\ref{thm:main}]
We first prove \eqref{eq:upper}. Put $M:=M(A)$ and $D:=D(A,X)$.
We may assume that $M>0$. We shall construct increasing sets of indices
such that two conditions hold. Outside each set we can use the estimate
in the definition of $D$. Moreover, the coefficients joining this set
to the complement of the next one will be small enough to apply
Lemma~\ref{lem:small}.

Put $N_0:=16$, $N_{j+1}:=N_j^4$ and $k_j:=N_j/2$ for $j\ge0$.
Let $J$ be the first $j$ with $N_j\ge n$. For $0\le j<J$ choose
$F_j\subseteq[n]$ with $|F_j|\le k_j$ attaining the minimum in
$D(A,X)$ at $k_j$. Set $I_{-1}:=\varnothing$ and $I_J:=[n]$.
For $j=0,\ldots,J-1$ choose $I_j$ of size $N_j$ containing
$I_{j-1}\cup F_j$. For $j\ge1$ include also every label $h$ such that
for some $i\in I_{j-1}$,
\[
 \max\{|a_{ih}|,|a_{hi}|\}> 2M N_{j-1}^{-3/2}.
\]
For each $i$ there are at most $N_{j-1}^3/4$ such labels since
$\sum_h(a_{ih}^2+a_{hi}^2)\le M^2$. Thus the total size required at step
$j\ge1$ is at most $N_{j-1}+N_j/2+N_j/4\le N_j$.
Fill unused places arbitrarily. In particular,
\begin{equation}\label{eq:remote}
 \max\{|a_{ih}|,|a_{hi}|\}\le 2M N_j^{-3/2}
 \qquad(i\in I_j,\ h\notin I_{j+1},\ 0\le j<J).
\end{equation}
The sets $P_j:=I_j\setminus I_{j-1}$, $0\le j\le J$, form a partition
of $[n]$. If $J=0$, the partition consists of $P_0=[n]$ alone.

We first consider the blocks on the diagonal and the two adjacent
block diagonals. For each $j$ let $\mathcal B_j$ consist of the submatrices of $A$ on
$P_j\times P_j$ and, if $j<J$, on $P_j\times P_{j+1}$ and
$P_{j+1}\times P_j$. Each of the three block diagonals has disjoint
row sets and disjoint column sets among its blocks. Hence the norm of
their sum after randomization is at most
$3\max_{0\le j\le J}\max_{B\in\mathcal B_j}\|Z_X(B)\|_{\op}$.

We choose an even integer $q_j$ of order $\log N_{j+1}$ such that
$q_j\le\Log k_{j-1}$ for $j\ge1$. More precisely, put $q_0:=2$ and
$q_j:=2\cdot4^{j-1}$ for $j\ge1$.
For $1\le j\le J$, both index sets of $B\in\mathcal B_j$ avoid
$I_{j-1}\supseteq F_{j-1}$. Since
\[
 q_j\le (4^j-1)\log 2=\log k_{j-1},
\]
extension by zero and monotonicity of moments give, with
$F_{j-1}^c=[n]\setminus F_{j-1}$,
\[
 R_X(B,q_j)\le R_X(A_{F_{j-1}^c,F_{j-1}^c},\Log k_{j-1})\le D.
\]
Every such $B$ has at most $N_{j+1}$ rows and columns, and
$\log(2N_{j+1})/q_j=(1+4^{j+2})(\log 2)/(2\cdot4^{j-1})$
is bounded by an absolute constant.
Applying \eqref{eq:block} with $2m=q_j$, we get
\[
 \bignorm{\|Z_X(B)\|_{\op}}_{q_j}\le C\kappa^2(M+D).
\]
For $j=0$ this follows from the Frobenius norm bound in $L_2$,
$\bignorm{\|Z_X(B)\|_{\mathrm F}}_2\le\kappa\sqrt{N_1}M$.
Thus for $u\ge2$, Markov's inequality gives
\[
 \Prob\left\{\max_{0\le j\le J}\max_{B\in\mathcal B_j}\|Z_X(B)\|_{\op}>
             u C\kappa^2(M+D)\right\}
 \le 3\sum_{j=0}^{J}u^{-q_j}\le 9u^{-2}.
\]
Hence
\[
 \E\max_{\substack{0\le j\le J\\B\in\mathcal B_j}}\|Z_X(B)\|_{\op}
 \le C\kappa^2(M+D)\left(2+\int_2^\infty 9u^{-2}\,du\right)
 \lesssim \kappa^2(M+D).
\]

It remains to consider the blocks $P_j\times P_l$ with $|j-l|\ge2$.
Order the indices according to $P_0,\ldots,P_J$, applying the same
permutation to the rows and columns of $A$ and $X$. This preserves
the norm, $M$ and $D$.
Define
\[
 b_{ih}:=a_{ih}\sum_{\substack{0\le j,l\le J\\ l\ge j+2}}
                   \ind_{\{i\in P_j,\ h\in P_l\}}.
\]
If $i\in P_j$, then $i\le N_j$. Whenever $l\ge j+2$ and $h\in P_l$,
we have $i\in I_j$ and $h\notin I_{j+1}$. Hence, by \eqref{eq:remote},
\[
 \max_h|b_{ih}|\le 2M N_j^{-3/2}\le 2M i^{-3/2}.
\]
For $j>J-2$ the corresponding rows of $(b_{ih})$ are zero. Since
$\|X_{ih}\|_4\le\kappa^2\|X_{ih}\|_1=\kappa^2$, Lemma~\ref{lem:small}
with $a=M$, $b=2M$ and $L=\kappa^2$ yields
\[
 \E\|(b_{ih}X_{ih})_{i,h\le n}\|_{\op}
 \le \big(\E\|(b_{ih}X_{ih})_{i,h\le n}\|_{\op}^2\big)^{1/2}
 \lesssim \kappa^2 M .
\]
For $l\le j-2$ we apply the same argument to the transposed matrix,
using the estimate for $|a_{hi}|$ in \eqref{eq:remote}. Summing the
bounds gives \eqref{eq:upper}.

To obtain \eqref{eq:lower}, apply \cite[Theorem 4.1]{LS} to
$(a_{ij}X_{ij})_{i,j\le n}$. These variables are independent, centered,
satisfy \eqref{eq:regular} and
$|a_{ij}|\le\|a_{ij}X_{ij}\|_2\le\kappa|a_{ij}|$.
The order of the moment in the cited theorem is $\log(k+1)$, which
dominates $\Log k$ for $k\ge3$. For $k=1,2$ the corresponding terms
in \eqref{eq:deletion} are at most
\[
 R_X(A,2)=\sup_{v,w\in B_2}
 \Big(\sum_{i,j\le n}a_{ij}^2v_i^2w_j^2\E X_{ij}^2\Big)^{1/2}
 \le\kappa\max_{i,j}|a_{ij}|\le\kappa M .
\]
This completes the proof of \eqref{eq:main}.
\end{proof}

For completeness, let us give the result in the normalization of
\cite[Conjecture 4.3]{LS}. Let $(Z_{ij})_{i,j\le n}$ be independent,
centered random variables with finite moments such that
$\|Z_{ij}\|_{2p}\le\kappa\|Z_{ij}\|_p$ for every $p\ge1$. Then
\begin{align*}
 \E\|(Z_{ij})_{i,j\le n}\|_{\op}
 \kapprox{}&\max_i\Big(\sum_j\E Z_{ij}^2\Big)^{1/2}
            +\max_j\Big(\sum_i\E Z_{ij}^2\Big)^{1/2}\\
 &+\max_{1\le k\le n}\ \min_{\substack{I\subseteq[n]\\ |I|\le k}}
   \ \sup_{v,w\in B_2}\norm{\sum_{i,j\notin I}Z_{ij}v_iw_j}_{\log(k+1)} .
\end{align*}
Here we use $(\E|Z|^q)^{1/q}$ also for $q=\log 2$.
Indeed, put $a_{ij}:=\E|Z_{ij}|$ and $X_{ij}:=Z_{ij}/a_{ij}$ whenever
$a_{ij}>0$. At the remaining indices use independent Rademacher variables
independent of $Z$. Then $a_{ij}X_{ij}=Z_{ij}$ almost surely and
$a_{ij}\le\|Z_{ij}\|_2\le\kappa a_{ij}$. For the upper bound choose
$F_j$ in the above proof using the moments of order $\log(k_j+1)$.
This is possible since $q_{j+1}\le\log k_j$ for $0\le j<J$.
The lower bound is exactly \cite[Theorem 4.1]{LS}.

\section{Proof of Proposition~\ref{prop:trace}}\label{sec:trace}

For independent Rademacher variables $\varepsilon_1,\ldots,\varepsilon_N$
every polynomial can be written as a multilinear polynomial since
$\varepsilon_i^2=1$. In particular, in the proof of
\cite[Theorem 1.3]{F} it suffices to keep track of the entries which
appear an odd number of times in a product.

For an arbitrary random variable satisfying \eqref{eq:regular}, powers
of a single variable have to be taken into account. Observe that even
for quadratic polynomials the inequality
$\|P(X)\|_4\le C(\kappa)\|P(X)\|_2$ may fail to hold uniformly in $X$.
Indeed, let $0<\delta<1$ and let $W$ take values $1$ and $2$ with
probabilities $1-\delta$ and $\delta$, respectively. For a Rademacher
variable $\varepsilon$ independent of $W$, put
\[
 X:=\frac{\varepsilon W}{1+\delta},\qquad
 P(x):=(1+\delta)^2x^2-1 .
\]
Then $\E|X|=1$ and $\|X\|_{2p}\le2\|X\|_p$ for all $p\ge1$, whereas
$P(X)=3\ind_{\{W=2\}}$ and consequently
$\|P(X)\|_4/\|P(X)\|_2=\delta^{-1/4}$.

The idea is to multiply the variables by independent bounded random
variables. Let $(X_e)_{e\in E}$ be a finite family of independent,
centered random variables. Let $(\theta_e)_{e\in E}$ be independent
random variables uniformly distributed on $[0,\pi]$, independent of $X$.
Define
\begin{equation}\label{eq:perturb}
 U_e:=1+\cos\theta_e,\qquad Y_e:=U_eX_e,\qquad e\in E.
\end{equation}
The variables $Y_e$ are independent and centered. We first verify that
the modification \eqref{eq:perturb} is admissible for our problem.

\begin{fact}\label{fact:smooth}
Let $E=[r]\times[s]$ and let $X_e$ have finite moments of all orders.
For every $r\times s$ matrix $B$, positive integer $m$ and $q\ge1$,
\begin{equation}\label{eq:smooth}
 \E\tr H_X(B)^{2m}\le\E\tr H_Y(B)^{2m},\qquad
 R_Y(B,q)\le 2R_X(B,q).
\end{equation}
\end{fact}

\begin{proof}
Since $\E U_e=1$ and $U$ is independent of $X$, we have
$\E[H_Y(B)\mid X]=H_X(B)$. For a symmetric matrix
$H$, $\tr H^{2m}$ is the $2m$-th power of its Schatten $2m$-norm.
The first inequality follows from conditional Jensen's inequality. For the second,
fix $U$ and coefficients $c_e$. Since $0\le U_e\le2$, the vector
$(U_e/2)_e$ is a convex
combination of zero-one vectors. For each set $J$,
$\sum_{e\in J}c_eX_e=\E[\sum_e c_eX_e\mid (X_e)_{e\in J}]$.
Thus the conditional $L_q$ norm over $X$ of $\sum_e c_eU_eX_e$ is at
most $2\|\sum_e c_eX_e\|_q$. Taking the $L_q$ norm with respect to $U$
gives the same bound. Substitute $c_{ij}=b_{ij}v_iw_j$ and take the
supremum over $v,w\in B_2$ to obtain the second inequality.
\end{proof}

We will now show that after the above modification we can compare
the fourth and second moments of an arbitrary polynomial. It is
important that the constant below depends on the total degree only
and is at most exponential in this degree for fixed $\kappa$.

\begin{lemma}\label{lem:poly}
Let $(X_e)_{e\in E}$ be a finite family of independent, centered random
variables such that $\E|X_e|=1$ and $\|X_e\|_{2p}\le\kappa\|X_e\|_p$
for all $p\ge1$. Let $Y_e$ be given by \eqref{eq:perturb}.
Then for every real polynomial $P$ of total degree at most $d$,
\[
 \|P(Y)\|_4\le (C\kappa)^d\|P(Y)\|_2
\]
with a numerical constant $C$.
\end{lemma}

\begin{proof}
The assertion is immediate for $d=0$. Consider first one variable
and put $P(y):=\sum_{j=0}^d c_jy^j$ with $d\ge1$. We would like to
estimate each $|c_j|\|X^j\|_2$ by $C^d\|P(Y)\|_2$.
This is the reason for choosing $1+\cos\theta$ in \eqref{eq:perturb}.
For each fixed $x$, expand
\[
 P(xu)=\sum_{k=0}^d b_k(x) T_k(u-1),
 \qquad T_k(\cos\theta)=\cos(k\theta).
\]
Orthogonality of the cosines gives
$\sum_k b_k(x)^2\le2\E_\theta |P(xU)|^2$.
The sum of the absolute coefficients of $T_k(u-1)$ is at most $5^k$.
Indeed, the first two polynomials are $1,u-1$ and the recurrence
$T_{k+1}(u-1)=2(u-1)T_k(u-1)-T_{k-1}(u-1)$ gives the induction step.
Comparing coefficients of $u^j$ and applying Cauchy--Schwarz gives
\[
 |c_j x^j|
 \le \Big(\sum_{k=0}^d 25^k\Big)^{1/2}
       \big(2\E_\theta |P(xU)|^2\big)^{1/2}.
\]
Taking $L_2$ in $x=X$ yields
$|c_j|\|X^j\|_2\le C_0^d\|P(Y)\|_2$ for all $j$.
For $j\ge1$, \eqref{eq:regular} at $p=2j$ gives
$\|Y^j\|_4\le 2^j\|X\|_{4j}^j\le(2\kappa)^j\|X^j\|_2$.
Hence
\[
 \|P(Y)\|_4\le\sum_{j=0}^d |c_j|\|Y^j\|_4
 \le C_0^d\sum_{j=0}^d(2\kappa)^j\|P(Y)\|_2
 \le (C_1\kappa)^d\|P(Y)\|_2 .
\]
Put $K:=C_1\kappa$, increasing $C_1$ if necessary so that $K\ge1$.

We now keep track of the total degree when combining variables.
For each $e$, let $(P_{e,j})_{j\ge0}$ be the orthonormal polynomials
for $Y_e$, with positive leading coefficients and $P_{e,0}=1$.
They exist in every degree since $Y_e$ has infinite support and all
moments are finite. Indeed, $\Prob(X_e\ne0)>0$ and $U_e$ is independent
of $X_e$ with a continuous distribution. For one coordinate omit $e$ and set
$G:=\sum_{j\ge1}b_jP_j(Y)$, with only finitely many nonzero terms.
Since $\E G=0$, expansion of the fourth power gives
\[
 \E|b_0+G|^4
 \le b_0^4+6b_0^2\|G\|_4^2+4|b_0|\|G\|_4^3+\|G\|_4^4
 \le (b_0^2+4\|G\|_4^2)^2.
\]
By the one-variable bound and $\sum_{j\ge1}4^{-j}=1/3$,
\[
 \|G\|_4\le\sum_{j\ge1} K^j|b_j|
 \le 3^{-1/2}\Big(\sum_{j\ge1}(2K)^{2j} b_j^2\Big)^{1/2}.
\]
In particular, with $L:=4K$,
\begin{equation}\label{eq:tensor}
 \norm{\sum_{j\ge0} b_jP_j(Y)}_4^2
 \le \sum_{j\ge0} L^{2j}b_j^2 .
\end{equation}
Notice that the coefficient of $b_0^2$ in \eqref{eq:tensor} equals one.
To see how this prevents a dependence on the number of variables,
write $Y'$ for all coordinates except $Y_e$ and let $b_j=b_j(Y')$.
Applying \eqref{eq:tensor} conditionally on $Y'$ and then Minkowski's
inequality, we get
\begin{align*}
 \norm{\sum_j b_j(Y')P_{e,j}(Y_e)}_4^2
 &=\norm{\left(\E_{Y_e}\left|\sum_j b_j(Y')P_{e,j}(Y_e)\right|^4
              \right)^{1/2}}_{L_2(Y')}\\
 &\le \norm{\sum_j L^{2j} b_j(Y')^2}_{L_2(Y')}
 \le \sum_j L^{2j}\|b_j(Y')\|_4^2 .
\end{align*}
For a multi-index $\alpha=(\alpha_e)_{e\in E}$ of nonnegative integers
put $|\alpha|:=\sum_e\alpha_e$. Since $P_{e,j}$ has degree $j$, the
products of total degree at most $d$ form an orthonormal basis of the
polynomials of degree at most $d$. Expanding
$P(Y)=\sum_{|\alpha|\le d}c_\alpha\prod_e P_{e,\alpha_e}(Y_e)$
and iterating the preceding estimate, we obtain
\[
 \|P(Y)\|_4^2\le\sum_{|\alpha|\le d}L^{2|\alpha|}c_\alpha^2
       \le L^{2d}\|P(Y)\|_2^2
\]
by independence and orthonormality.
\end{proof}

\begin{proof}[Proof of Proposition~\ref{prop:trace}]
Let $B=(b_{ij})_{i\le r,j\le s}$, and recall that we want to bound
$\E\tr H_X(B)^{2m}$. By \eqref{eq:smooth} it suffices to do so for
\[
 H:=H_Y(B)=
 \begin{pmatrix} 0 & (b_{ij}Y_{ij})\\ (b_{ij}Y_{ij})^{\mathsf T} & 0\end{pmatrix}.
\]
We follow the idea of Fang \cite[Section 2]{F} of grouping the terms
according to the sets of vertices involved. We will apply it directly
to polynomials in the entries of $H$.

Consider the bipartite graph whose vertex set $V$ consists of disjoint
copies of $[r]$ and $[s]$. Each nonzero $b_{ij}$ gives an undirected edge
$e$ of weight $b_e:=b_{ij}$ between these sets. Both corresponding
entries of $H$ equal $b_eY_e$. Let $E$ be the set of edges.

Let $\mathcal H_m$ be the space of $\R^V$-valued polynomials in $(Y_e)_{e\in E}$
of total degree at most $m$, with inner product $\E\langle f,g\rangle$.
Denote by $\Pi_m$ the orthogonal projection onto $\mathcal H_m$ in
$L_2(\Omega;\R^V)$ and define
\[
 Kf:=\Pi_m(Hf),\qquad f\in\mathcal H_m .
\]
All entries of $Hf$ are square integrable since they are polynomials
and all moments exist. Symmetry of $H$ gives
$\langle Kf,g\rangle_{\mathcal H_m}=\E\langle Hf,g\rangle
=\langle f,Kg\rangle_{\mathcal H_m}$.
For a constant coordinate vector $\mathbf e_v$, the polynomial
$H^j\mathbf e_v$ has degree at most $j$. Thus by induction
$K^j\mathbf e_v=H^j\mathbf e_v$ for $0\le j\le m$, and
\begin{equation}\label{eq:powers}
 \E\tr H^{2m}=\sum_{v\in V}\E\|H^m\mathbf e_v\|_2^2
       =\sum_{v\in V}\|K^m\mathbf e_v\|_{\mathcal H_m}^2
       \le (r+s)\|K\|_{\op}^{2m}.
\end{equation}
This allows us to use all polynomials of degree at most $m$ without
any restrictions arising from the starting vertex of a walk.

Recall that $P_{e,j}$ is the orthonormal polynomial of degree $j$ for
the law of $Y_e$, with positive leading coefficient. Use the following
orthonormal basis of $\mathcal H_m$,
\[
 \mathbf e_v P_\alpha(Y),\qquad
 P_\alpha(Y):=\prod_{e\in E}P_{e,\alpha_e}(Y_e),
 \qquad v\in V,\quad |\alpha|\le m .
\]
Associate to each basis vector the set
\[
 S(v,\alpha):=\{v\}\cup\bigcup_{\alpha_e>0} e .
\]
Its cardinality is at most $2m+1$. A nonzero matrix element from
$(v,\alpha)$ to $(u,\beta)$ requires $e=\{v,u\}\in E$ and
$\alpha_h=\beta_h$ for $h\ne e$. Its value is
\[
 b_e\,\E\big[Y_e P_{e,\alpha_e}(Y_e)P_{e,\beta_e}(Y_e)\big].
\]
If $\alpha_e$ and $\beta_e$ are both positive, $e=\{v,u\}$ occurs
in both unions, so $S(v,\alpha)=S(u,\beta)$. If both vanish, the
element is zero by centering. If $\alpha_e=0$, a nonzero element
requires $\beta_e=1$, since $P_{e,1}(Y_e)=Y_e/\|Y_e\|_2$.
In this case the matrix element is $b_e\|Y_e\|_2$ and
$S(u,\beta)=S(v,\alpha)\cup\{u\}$. The case $\beta_e=0$ follows
by interchanging $(v,\alpha)$ and $(u,\beta)$.

Let $T$ be the matrix given by
\[
 T_{(u,\beta),(v,\alpha)}
 :=K_{(u,\beta),(v,\alpha)}\ind_{\{u\notin S(v,\alpha)\}} .
\]
If this entry is nonzero, there is exactly one edge incident to $u$
with positive degree in $\beta$, and this degree is one. Its other endpoint gives
$v$, and setting its degree to zero recovers $\alpha$. Thus every
row of $T$ has at most one nonzero entry. Its columns are orthogonal,
and the squared norm of the column indexed by $(v,\alpha)$ is at most
\[
 \sum_{e\ni v} b_e^2\|Y_e\|_2^2\le4\kappa^2 M(B)^2 .
\]
For every set $S$ occurring above, let $K_S$ be the compression
of $K$ to the span of the basis vectors with $S(v,\alpha)=S$.
By the preceding argument,
\begin{equation}\label{eq:split}
 K=T+T^*+\bigoplus_S K_S,\qquad
 \|K\|_{\op}\le4\kappa M(B)+\max_S\|K_S\|_{\op}.
\end{equation}
It remains to show that $\|K_S\|_{\op}\lesssim\kappa^2 R_X(B,2m)$
for every $S$. We will use the fact that $|S|\le 2m+1$.

Let $H_S$ be the principal submatrix of $H$ on $S$.
For $f$ in the subspace indexed by $S$, the coordinates outside $S$
vanish. Put $q:=2m$, $q':=q/(q-1)$. By Hölder's inequality,
\[
 |\langle K_S f,f\rangle_{\mathcal H_m}|
 =|\E\langle H_S f,f\rangle|
 \le \bignorm{\|H_S\|_{\op}}_q\,\bignorm{\|f\|_2^2}_{q'} .
\]
Here and below we identify $f$ with its restriction to $S$.
For each coordinate, $1/(2q')=(1-1/m)/2+(1/m)/4$, so
Lemma~\ref{lem:poly} gives
\begin{align*}
 \|f_v\|_{2q'}&\le\|f_v\|_2^{1-1/m}\|f_v\|_4^{1/m}
   \le C\kappa\|f_v\|_2,\\
 \bignorm{\|f\|_2^2}_{q'}&\le\sum_{v\in S}\|f_v\|_{2q'}^2
   \le C^2\kappa^2\E\|f\|_2^2 .
\end{align*}
For $m=1$ the first bound uses just the $L_4$ estimate.

We now estimate $\bignorm{\|H_S\|_{\op}}_q$.
By Fact~\ref{fact:net} there is a set $\mathcal N$ of at most
$9^{|S|}$ unit vectors in $\R^S$ such that
$\|H_S\|_{\op}\le 2\max_{z\in\mathcal N}|z^{\mathsf T}H_Sz|$.
For $z\in\mathcal N$ with zero extension $(x,y)$ to $V$,
\[
 \|z^{\mathsf T}H_Sz\|_q
 =2\|x^{\mathsf T}Z_Y(B)y\|_q
 \le 2\|x\|_2\|y\|_2 R_Y(B,q)\le R_Y(B,q).
\]
Bounding the $q$-th power of a maximum by the sum yields
\[
 \bignorm{\|H_S\|_{\op}}_q\le 2\cdot9^{(2m+1)/(2m)}R_Y(B,2m)
      \lesssim R_X(B,2m)
\]
by \eqref{eq:smooth}. Since $K_S$ is self-adjoint, these bounds give
$\|K_S\|_{\op}\lesssim\kappa^2 R_X(B,2m)$ uniformly in $S$.
The maximum in \eqref{eq:split} is over deterministic operator norms.
In particular, the number of possible sets $S$ incurs no cost.

Finally, by \eqref{eq:smooth}, \eqref{eq:powers} and \eqref{eq:split},
\[
 \left(\frac{\E\tr H_X(B)^{2m}}{r+s}\right)^{1/(2m)}
 \le\left(\frac{\E\tr H^{2m}}{r+s}\right)^{1/(2m)}
 \le\|K\|_{\op}\lesssim\kappa M(B)+\kappa^2 R_X(B,2m),
\]
which proves \eqref{eq:trace}.
\end{proof}

\section{Proof of Theorem~\ref{thm:sparse}}\label{sec:sparse}

Recall that $S_p(A)$ is the largest operator norm of a matrix obtained
from $(|a_{ij}|)$ by keeping at most $p$ entries and setting the others
equal to zero. The upper bounds in \eqref{eq:sharp-p} and
\eqref{eq:sharp-n} follow from \eqref{eq:sparse-upper} and
\eqref{eq:untrimmed} with $X_{ij}=\varepsilon_{ij}$ and $\kappa=1$.
To prove the lower bounds we will use the following construction.

\begin{proposition}\label{prop:sparse}
For every sufficiently large integer $m$, with $d=m^2$ and $p=m^3$,
there exists a deterministic nonnegative $d\times d$ matrix $A$ such that
\[
 M(A)+S_p(A)\le C\sqrt p,\qquad
 R_\varepsilon(A,p/2)\ge c\sqrt{p\log p}
\]
for numerical constants $c,C>0$.
\end{proposition}

\begin{proof}
Choose the entries of $A$ independently with the law of
$V:=\min\{U^{-1/2},\sqrt m\}$, where $U$ is uniform on $(0,1)$.
The truncation ensures $M(A)\le 2\sqrt{dm}=2\sqrt p$.
The tail bound $\Prob(V>t)\le t^{-2}$ for $t>0$ yields a uniform
estimate on the sum of the $p$ largest weighted entries, while
$\E V^2=1+\log m$ gives the extra factor in the weak moment.

Fix Euclidean unit vectors $v,w$ and set $c_{ij}:=|v_iw_j|$.
For $\lambda:=p^{-1/2}$ define
\[
 T(v,w):=\sum_{i,j}(a_{ij}c_{ij}-\lambda)_+ .
\]
Every $F$ of size at most $p$ satisfies
$\sum_{(i,j)\in F}a_{ij}c_{ij}\le p\lambda+T(v,w)=\sqrt p+T(v,w)$.
Since $\sum c_{ij}^2=1$,
\[
 \E T(v,w)=\sum_{i,j}\int_\lambda^\infty
      \Prob(a_{ij}c_{ij}>u)\,du
 \le \sum_{i,j}\frac{c_{ij}^2}{\lambda}=\sqrt p.
\]
The summands are independent, with ranges of length at most
$\sqrt m\,c_{ij}$. By Hoeffding's inequality \cite[Theorem 2]{H},
\[
 \Prob\{T(v,w)>3\sqrt p\}\le\exp(-8p/m)=\exp(-8d).
\]
Let $\mathcal N_d$ be the set given by Fact~\ref{fact:net}.
Except on an event of probability at most $9^{2d}e^{-8d}$, every
pair $v,w\in\mathcal N_d$ satisfies $\sum_{(i,j)\in F} a_{ij}c_{ij}\le4\sqrt p$ simultaneously for
all $F$ with $|F|\le p$. Applying Fact~\ref{fact:net} to every restriction gives
\[
 \Prob\{S_p(A)>8\sqrt p\}\le9^{2d}e^{-8d}.
\]

On the other hand, $\E V^4=2m-1$, by integrating
$\min\{u^{-2},m^2\}$ over $(0,1)$. Hence
\[
 \Prob\left\{\sum_{i,j}a_{ij}^2<\tfrac12 d^2(1+\log m)\right\}
 \le\frac{8m}{d^2(1+\log m)^2}
\]
by Chebyshev's inequality. The sum of the two failure probabilities
is less than one for sufficiently large $m$. Fix one realization
satisfying both estimates. Let $(a_l^*)$ be its entries in
nonincreasing order. Since $pm=d^2$,
\[
 \sum_{l>p}(a_l^*)^2\ge\tfrac12 d^2(1+\log m)-pm
 \gtrsim d^2\log m.
\]
Take $v=w=d^{-1/2}(1,\ldots,1)$. The lower estimate for Rademacher
sums of Hitczenko \cite{Hi}, in the form recalled in \cite[p.~3]{LS}, gives
\[
 R_\varepsilon(A,p/2)
 \ge \frac1d\norm{\sum_{i,j}a_{ij}\varepsilon_{ij}}_{p/2}
 \gtrsim \frac{\sqrt p}{d}\Big(\sum_{l>p}(a_l^*)^2\Big)^{1/2}
 \gtrsim \sqrt{p\log p}.
\]
In the second inequality we used $\sum_{l>p/2}(a_l^*)^2\ge\sum_{l>p}(a_l^*)^2$.
\end{proof}

\begin{proof}[Proof of Theorem~\ref{thm:sparse}]
Fix $p$ sufficiently large. Put $m:=\lceil p^{1/3}\rceil$ and
$r:=m^3$, so that $p\le r\le 3p/2$ for all sufficiently large $p$.
Apply Proposition~\ref{prop:sparse} with $r$ in place of $p$.
For the resulting $d\times d$ matrix $A$, $d=m^2$, we have
\begin{equation}\label{eq:matrix-example}
 M(A)+S_p(A)\lesssim\sqrt p,\qquad
 R_\varepsilon(A,3p/4)\ge R_\varepsilon(A,r/2)
          \gtrsim\sqrt{p\log p}.
\end{equation}
This proves the lower bound in \eqref{eq:sharp-p}.

Now let $n$ be sufficiently large and apply \eqref{eq:matrix-example}
with $p=\Log n$. Let $\widetilde A$ be the $n\times n$ block diagonal
matrix consisting of $\lfloor n/d\rfloor$ copies of $A$ and zeros
on the remaining rows and columns. Since the operator norm of a block
diagonal matrix equals the maximum of the norms of its blocks,
\[
 M(\widetilde A)=M(A),\qquad S_p(\widetilde A)=S_p(A).
\]
Put $k:=\lceil n^{3/4}\rceil$. As $d\approx(\log n)^{2/3}$,
$\lfloor n/d\rfloor>k$ for sufficiently large $n$. Thus after removing
any $k$ rows and columns with the same labels at least one copy of
$A$ remains intact. Taking vectors supported on this copy in
\eqref{eq:deletion} and using $\Log k\ge 3p/4$, we obtain
\[
 \E\|(\widetilde a_{ij}\varepsilon_{ij})_{i,j\le n}\|_{\op}
 \gtrsim D(\widetilde A,\varepsilon)
 \ge R_\varepsilon(A,3p/4)\gtrsim\sqrt{p\log p}.
\]
Together with \eqref{eq:matrix-example} this proves the lower bound in
\eqref{eq:sharp-n}. For bounded $p$ in \eqref{eq:sharp-p} or bounded $n$
in \eqref{eq:sharp-n}, a matrix with a single nonzero entry suffices.
\end{proof}

Finally, let us relate \eqref{eq:sharp-p} to \cite[Theorem 1.2]{M}.
There the normalization is $\E|X_{ij}|=1/e$. For
$X_{ij}=\varepsilon_{ij}/e$ the functions in \cite[(8)]{M} are
\[
 \widehat N^X_{ij}(t)=
 \begin{cases}
 t^2,& |t|\le1,\\
 +\infty,& |t|>1.
 \end{cases}
\]
Thus $B_p^X=\{t:\max_{i,j}|t_{ij}|\le1,\ \sum_{i,j}t_{ij}^2\le p\}$.
For every $I\subseteq[n]^2$ of cardinality at most $p$,
\[
 \sup_{t\in B_p^X}\bignorm{(a_{ij}t_{ij}\ind_{\{(i,j)\in I\}})_{ij}}_{\op}
 =\bignorm{(|a_{ij}|\ind_{\{(i,j)\in I\}})_{ij}}_{\op}.
\]
Indeed, the upper bound follows by taking absolute values in the
bilinear form, and equality holds for
$t_{ij}=\operatorname{sgn}(a_{ij})\ind_{\{(i,j)\in I\}}$.
Taking the maximum over $I$ gives $S_p(A)$, whereas
$R_X(A,p)=e^{-1}R_\varepsilon(A,p)$. For integer $p\le n^2$ we may
equivalently maximize over sets of cardinality exactly $p$.
Consequently the factor $\sqrt{\Log p}$ in the upper bound of
\cite[Theorem 1.2]{M} is optimal up to a numerical constant.

\paragraph{Use of AI.}
This paper was prepared with the assistance of GPT ASTA 6.3.

\end{document}